\documentclass[11pt,a4paper]{article}
\usepackage[margin=24mm,top=22mm,bottom=22mm]{geometry}
\usepackage{amsmath,amssymb,amsthm,hyperref}
\hypersetup{colorlinks=true,linkcolor=black,citecolor=blue,urlcolor=blue,
 pdftitle={Ten existential witnesses for the integers in the rationals},
 pdfauthor={Mihai Prunescu and Radu Negulescu},bookmarksnumbered=true}
\newcommand{\Q}{\mathbb Q}\newcommand{\Z}{\mathbb Z}\newcommand{\N}{\mathbb N}
\newcommand{\PP}{\mathbb P}\newcommand{\calJ}{\mathcal J}

\newtheorem{theorem}{Theorem}[section]
\newtheorem{lemma}[theorem]{Lemma}\newtheorem{proposition}[theorem]{Proposition}

\theoremstyle{definition}\newtheorem{example}[theorem]{Example}
\newtheorem{quotedresult}[theorem]{Result from the literature}

\numberwithin{equation}{section}
\title{Ten existential witnesses for the integers in the rationals}
\author{Mihai Prunescu\thanks{Research Center for Logic, Optimization and Security,
Faculty of Mathematics and Computer Science, University of Bucharest, Bucharest, Romania,
and Simion Stoilow Institute of Mathematics of the Romanian Academy, Bucharest, Romania.
\texttt{mihai.prunescu@gmail.com}, \texttt{mihai.prunescu@imar.ro}.}
\and Radu Negulescu\thanks{Independent Researcher.
\texttt{radu.negulescu@uwaterloo.ca}, \texttt{rnegules@gmail.com}.}}
\date{31 December 2026}
\makeatletter
\let\@fnsymbol\@arabic
\makeatother
\begin{document}
\maketitle
\begin{abstract}
We specify an integer polynomial with one free variable and ten existentially
quantified rational variables whose projection is $\{0,1,2,\ldots\}$. Substituting
the square of the free variable gives a definition of $\mathbb Z$ in $\mathbb Q$
with the same ten witnesses. The recent rational $abc$ theorem gives a quantitative
height estimate for a sum of twelfth powers. The truncated Vojta inequality
applied to a marked surface and to finitely many lines supplies the second
height estimate. In a specialization of Sun's elliptic comparison, each of
twelve marks tests the same integer. Thus every prime at which the comparison
succeeds divides a single numerator unless the comparison is exact. We give
a finite prescription for the coefficients, including the treatment of the
identity point and of repeated algebraic roots.
\end{abstract}
\noindent\textit{2020 Mathematics Subject Classification.} Primary 11U05.
Secondary 11G05, 11G50.\\
\textit{Keywords.} Diophantine definition, Hilbert's tenth problem, rational
$abc$ theorem, elliptic curves, heights.
\section{Introduction}\label{sec:intro}
A Diophantine definition of the integers in the rationals asks for a single
polynomial equation whose rational solutions have precisely the integers as
their first coordinates. How many other rational coordinates suffice?
We count existentially quantified rational variables. The displayed argument
$x$ is free. We use $\N=\{0,1,2,\ldots\}$ throughout. A definition with ten
witnesses has eleven polynomial variables in all.
\begin{theorem}\label{th:main}
There is a polynomial $\mathcal P\in\Z[X,Y_1,\ldots,Y_{10}]$,
specified by finite arithmetic operations and products in this paper, such that
for every $x\in\Q$,
\begin{align*}
 x\in\N &\iff \exists\mathbf y\in\Q^{10}\quad \mathcal P(x;\mathbf y)=0,\\
 x\in\Z &\iff \exists\mathbf y\in\Q^{10}\quad \mathcal P(x^2;\mathbf y)=0 .
\end{align*}
\end{theorem}

The recently proved \(abc\) theorem changes how one can count the
variables in a Diophantine definition over \(\mathbb Q\). For coprime
positive integers \(a+b=c\), it bounds \(c\) in terms of the product
of the distinct primes dividing \(abc\) \cite{abc}. In the construction
below its exponent-two estimate controls the heights of several rational
numbers through a single expression made from sums of twelfth powers.
A second input is the truncated height inequality of Vojta
\cite{VojtaOAI,AAC}. On a marked surface this inequality counts a prime
only once, even when the point meets two marked fibers modulo that
prime. Sun had already observed a gain from
\(abc\) in the number of existential variables \cite{Sun26}.

The distinction between integer and rational solutions goes back to
Hilbert's tenth problem. Davis, Putnam and Robinson represented every
recursively enumerable set by an exponential Diophantine equation over
the natural numbers \cite{DPR}. Matiyasevich completed the passage to
ordinary polynomial equations \cite{Mat}. Over the rationals, Prunescu
defined the natural numbers by exponential Diophantine conditions and
subsequently treated the passage from a finite conjunction to a single
exponential equation \cite{Prunescu20,Prunescu25}. The formula studied
here uses only additions and multiplications. Its powers have fixed
integer exponents.

For first-order definitions in the ring language, the quantifier
direction also matters. Koenigsmann obtained a universal definition
of $\Z$ in $\Q$ \cite{Koenigsmann}, and Daans obtained one with ten
universal quantifiers \cite{Daans}. A universal definition gives an
existential test for the complement. Here the existential witnesses
certify membership in the integers themselves.

OpenAI proved in October 2026 that there is no algorithm deciding
whether an arbitrary integer-coefficient polynomial has a rational
zero \cite{HTPQ}. A further question asks for one fixed polynomial
whose first coordinates of rational zeros are precisely the integers.
G.~Conant and the \(\mathbb Z\mathbb Q\) Diophantine Project contributors gave an explicit equation
\cite{ZQProject}. Bhargava and Burungale obtained total degree at most
four \cite{BB}. Their construction uses a Diophantine model of the
integers on an elliptic curve to produce intervals containing integers.
A bound on the denominator of a rational input can identify it with
the integer in such an interval.

For comparison, count the existential rational variables in
\(F(x,w_1,\ldots,w_m)=0\), keeping the input \(x\) free. Sun obtained
\(m=26\) and, assuming \(abc\) at the time, \(m=16\) \cite{Sun26}.
Sun and Li proved \(m=19\) \cite{SunLi}. Sun's subsequent
seventeen-variable theorem concerns the decision problem for varying
polynomials in seventeen total variables \cite[Theorem~1.1]{Sun}.
Brox's project repository already reports a definition with ten
witnesses and total degree at most \(63\,745\), under ordinary rational
\(abc\) and its cited arithmetic inputs. It describes the choice of its
integer parameter as ineffective \cite{Brox}.
Sun's supply of primes develops the work of Achenjang and Woo
\cite{AW}; his simultaneous square conditions use the genus-point
criterion of Tian, Yuan and Zhang \cite{TYZ}. We specialize Sun's arithmetic comparison \cite{Sun} to a fixed
membership test. Ten witnesses give eleven polynomial variables
including the input. Here the coefficient prescription fixes the scale exponent at $48$ and
specifies the exceptional polynomial. The claim is an upper bound on
the witness count; the degree and expanded length are not optimized.

\subsection{How the definition works}
The construction has three parts: an integer index on an elliptic curve,
a test forcing its value, and a way to express all the tests by one polynomial.
We describe the entire argument here before introducing its constants.

First take the rank-one curve over $F=\Q(\sqrt2)$ used by Sun \cite{Sun}.
A fixed multiplication map $[m]$ has image precisely $\Z P$ for one
point $P$ of infinite order. Requiring a point $N$ to be an image
therefore attaches an integer $n$ to $N=[n]P$. Requiring a preimage on $E(F)$ imposes this condition in coordinates.
The integer $n$ is never quantified in the defining formula. For a
rational input $x$ the intended comparison is $n=-x^2$. If this
equality can be forced, the denominator of $x$ must already be one.

Two other image points $H,U$ implement the comparison. The rational
coordinates of $1/x_E(N)$, with value zero at the identity, and the
numbers $-x^2,x$ enter a fixed recursion of sums of twelfth powers.
Its final value determines a positive scale $A=K^{48}$. A rational
slope $\eta$ supplies two coordinates $t_0=\eta$, $t_1=\eta/A$.
On each coordinate line we mark $0,\infty$ and the twelve values
$\pm 2^{30j}$, $0\le j\le5$. At a prime where exactly one finite
nonzero mark is hit to order one, Sun's local test compares $-x^2$
with $n$. After discarding primes dividing the numerator or denominator
of a sign expression $\Lambda$, every successful comparison gives
$p\mid\operatorname{num}(-x^2-n)$ if the difference is nonzero.
All twelve marks give this \emph{same} numerator. This is the gain
from specializing the comparison to a membership test.

Two height arguments turn these congruences into equality. The
effective $abc$ theorem prevents a large rational entry from being
lost in the recursion. Consequently the height of $-x^2-n$ is small
relative to $h(t_0)+h(t_1)$. The truncated Vojta inequality on
$\PP^1\times\PP^1$ forces enough different primes of simple contact
to exceed that numerator bound, even after the discarded primes
are paid for. One issue arises because the numerical scale $A$ is
already fixed before choosing $\eta$. A whole line $t_1=t_0/A$ can
belong to the exceptional locus of the surface theorem. We identify
all such line factors in a finite product. On each removed line we
apply the one-dimensional inequality anew, this time with twenty-six
distinct marks. The resulting single polynomial has nonzero restriction
on every allowed line, and its nonvanishing gives the required height
estimate there as well.

The final two square conditions have two roles. Their parity condition
enforces the local comparisons, and their sign condition gives
$\Lambda=(1+Mx)(\eta^2+4)-1>0$. Once $x$ is integral this excludes
every negative input. Conversely, for $x\in\N$, take $N=[-x^2]P$
and fix its scale. Sun's prime theorem provides infinitely many slopes
on that line. A slope avoiding the finitely many polynomial zeros
admits one comparison point $H$ chosen by congruences and $U=[-x^2]H$.
The local and real conditions for the two square tests then all hold.
For example, at $x=3$ the chosen $N$ is $[-9]P$, while at $x=0$ it
is the identity. At $x=3/2$ the equality would ask for index $-9/4$.
At $x=-3$ the index exists, but the sign condition fails.

Finally, the three preimages need six rational numbers for their
abscissas in $F$. For fixed abscissas there are only finitely many
possible ordinates. Sun's finite-root construction represents their
choices and the two square roots by one further rational variable;
the other three are $\eta,s,t$. This gives the count $6+1+3=10$.
The proof gives the coefficient prescription in
\eqref{eq:membershippoly}. It uses finite products and integer arithmetic
whose sizes make a fully expanded list of coefficients impractical.

\section{The rational conditions before eliminating the square roots}\label{sec:query}
We specify a condition $\mathcal C(x)$ on $x\in\Q$ that will be translated
into one polynomial in Section~\ref{sec:polynomial}. Computations in
the quadratic field are interpreted in the basis $1,\sqrt2$.
For the sign and comparison constants put
\[
 M=8\prod_{\substack{3\le p\le1000\\p\ {\rm prime}}}p,\qquad
 C=154\prod_{p\in\Sigma}p^{2000},\quad \Sigma=\{p\text{ prime}:p\le 2^{450}\}.
\]
Appendix~\ref{app:data} records the checks for these data. All primes of bad reduction are in $\Sigma$ because the discriminant of the
integral model below is $64d_0^6$ and $N_{F/\Q}(d_0)=7$.
Distinct marks differ by at most $2^{151}$, so their nonzero differences
also have all their prime factors in $\Sigma$.

\paragraph{The point carrying the integer.} The input is
\(x\in\Q\). In Sun's change of variables \cite[(1.1)--(1.2)]{Sun}, specialize the test polynomial
to \(P_0=X_1\), put \(s_0=0\), use vector \((1,0,0)\) and use
power 2 in that change of variables. Indeed the leading homogeneous
part is $X_1$, its value on the chosen direction is one, and Sun's
required inequality on the exponent is $2>1+\log_2 1$. It gives \(q=u_1+w^2\) and
\(\tau=w\). Set \(w=x\), \((u_1,u_2,u_3)=(-x^2,0,0)\), and set the
second and third index points to the identity. Thus \(q=0\) identically.
Write \(N\) for the first index point.
Use $F=\Q(r)$, $r^2=2$, and write $\sigma$ for the involution
$r\mapsto-r$. Take $d_0=75-53r$ and $E:y_E^2=x_E^3-d_0^2x_E$. Set $Z=-x_E/y_E$, $\rho=1/x_E$, with $Z(O)=\rho(O)=0$.
Choose three points $N,H,U\in[m]E(F)$, where $m=10780$ and
$[m]E(F)=\Z P$. Here $\lambda=3-2r$, $P=[m](\lambda^2(1+r),2r\lambda^3)$, and $r=\sqrt2$. Lemma~\ref{app:index} proves the assertion about the image for this
particular $m$ and $P$. The points at which $x_E$ or $y_E$ vanishes
are two-torsion, so the two functions are defined everywhere on the
image with the conventions at $O$.

\paragraph{Scale and slopes.} Write $\rho(N)=r_1+r_2r$, and set
\[
 (r_3,\ldots,r_{10})=(0,0,0,0,-x^2,0,0,x),\qquad
 T_1=r_1,\qquad T_j=T_{j-1}^{12}+r_j^{12}\quad(2\le j\le10).
\]
At the fixed index $i=0$ define
\[
 K=10+\frac{154T_{10}^{1024}}{1+T_{10}^{1024}},\qquad
 A=K^{48},\qquad t_0=\eta,\quad t_1=\eta/A .
\]
Here \(10\le K<164\). Set
\[
 \begin{aligned}
 \Lambda&=(1+Mx)(\eta^2+4)-1,& R&=\frac{\Lambda}{1+\Lambda^2},\\
 f(X)&=\prod_{j=0}^5(X^2-2^{60j}),&
 J&=\prod_{\nu=0}^1\frac{f(t_\nu)}{t_\nu^{14}}.
 \end{aligned}
\]
With the polynomial $G_{\rm all}$ of \eqref{eq:all}, require $G_{\rm all}(t_0,t_1)t_0t_1J\Lambda\ne0$.
\paragraph{Checking a mark.} Let $V=H-[C]P$ and $W=U-[C]N$, and require $H,V\ne O$. Form the list
\[
 \mathcal D=\left(\rho(H),\rho(U),\rho(V^\sigma),\rho(W^\sigma),
 \frac{Z(U)}{Z(H)}+x^2,\frac{Z(W^\sigma)}{Z(V^\sigma)}+x^2\right).
\]
All twelve marks use this same list because $u(a)=-x^2$ and $N(a)=N$.
Conjugated coordinates are evaluated on the conjugate curve. For
$a\in\calJ=\{\pm2^{30j}:0\le j\le5\}$ put
\[
 g_a=(t_0-a)(t_1-a),\qquad S_a=\frac{11J}{11J+g_a^2},\qquad
 \mathcal B(\xi)=\frac{154J}{154J+\xi^4}.
\]
These are Sun's rational functions \cite[(4.3)--(4.6)]{Sun}.
The product over $\mathcal D$ runs through its six entries with multiplicity.
Set
\[
 \begin{aligned}\Psi&=\prod_{a\in\calJ}\left(1-S_a+S_a\prod_{\xi\in\mathcal D} \mathcal B(\xi)\right),
 &\Theta&=\Psi+\Psi^\sigma,\\
 B_*&=\Theta^2+\frac{11RJ}{1+J^2},& b&=\frac{112JR^4}{B_*^2}.\end{aligned}
\]
Require every denominator on its chart to be nonzero. In particular $\Theta,B_*,b$ are rational. Finally impose
\[
 z_*^2=(1-b)(s^4-b^2)(t^4-b^2),\qquad
 \Lambda z_0^2=(s^2+b)(t^2+b),\qquad z_*z_0\ne0.
\]
The variables $s,t,\eta,z_*,z_0$ here are rational. The two $z$'s
will be represented together with the point ordinates by one rational root.

\section{Arithmetic results used in the proof}\label{sec:arithmetic-inputs}

\subsection{Effective height inequalities}
For a positive integer $n$ put $\operatorname{rad}(n)=\prod_{p\mid n}p$,
where each prime occurs once. Heights in this article are logarithmic and
$h(a/b)=\log\max(|a|,b)$ for $a/b$ in lowest terms, $b>0$.
Write $T_0(v)=v$ and $T_{j+1}(v)=2^{T_j(v)}$ for a tower of twos;
this temporary notation distinguishes towers from height coordinates.

\begin{theorem}[Effective rational $abc$, exponent two
 {\cite[Theorem A]{abc}}]\label{lit:abc}
For $\varepsilon>0$ put $n_\varepsilon=1+\lceil1/\varepsilon\rceil$.
If $a,b$ are relatively prime positive integers and $c=a+b$, then
\[
 c\le \max\{T_6(10^{15}n_\varepsilon),
                   \operatorname{rad}(abc)^{1+\varepsilon}\}.
\]
\end{theorem}
Take $\varepsilon=1$. Then $n_\varepsilon=2$ and
$L=T_6(2\cdot10^{15})$. Both $L$ and the squared radical are at least
one, so the theorem gives the form used in Lemma~\ref{lem:amplification},
namely $c\le L\operatorname{rad}(abc)^2$. We use the explicit
multiplier so that the coefficient prescription can incorporate it.

The second theorem bounds a sum of local contributions. If $S$ contains
the real place, the truncated count on a rational point is
$N^{(1)}_S(D;P)=\sum_{p\notin S}\min(\lambda_{D,p}(P),\log p)$
for the model local heights used here. On the marked products in this
article the terms $\lambda_{D,p}$ are nonnegative integral multiples
of $\log p$. Thus a contact of any positive multiplicity contributes
exactly $\log p$, including at an intersection of components.

\begin{theorem}[Explicit truncated height inequality over $\Q$,
 {\cite[\texttt{Theorems.vojta\_explicit}]{AAC}}]\label{lit:vojta}
Suppose $X/\Q$ is smooth, proper and integral, $D$ is a reduced
normal-crossings divisor, $K_X$ a canonical divisor and $I$ a big
divisor. Fix a presentation of these data of size at most $g$ in the
sense specified below. Set
\[
 M_g=(T_5((400(g+1))^2))!,\qquad
 E_g=T_3\bigl(5^{\,2^{(300(g+1))^4}}\bigr).
\]
Suppose the three systems of local heights have common modulus $N$
at $M_g$. For a finite set $S$ containing the real place and a
rational point $P$ outside the exception of size $E_g$ one has
\[
 h_{K_X}(P)+h_D(P)
 \le N_S^{(1)}(D;P)+\tfrac14 h_I(P)
       +E_g+6\log N+\sum_{p\in S,\;p\text{ finite}}\log p .
\]
\end{theorem}

For precision, take $q+1$ nonempty affine charts with $s$ coordinates
on each. Choose a transcendence basis $\boldsymbol\tau$ among the first
chart's coordinates. The presentation includes local equations of the
three divisors, the coefficient of a rational top form with divisor
$K_X$ relative to $d\tau_1\wedge\cdots\wedge d\tau_{\dim X}$,
and sections $s_0,\ldots,s_{\dim X}$ of $kI$ with algebraically
independent ratios $s_i/s_0$ for $i>0$.
One must have $q+s\le g$, $1\le k\le g$, and for each of the
listed functions $f$, including each chart coordinate, a nonzero
relation $Q(f,\boldsymbol\tau)=0$ of total degree $\le g$ and sum of
absolute integer coefficients $\le2^g$. A common modulus $N$ means
that, over every number-field extension and at every place $w$, on a
chart with coordinates of norm at most
$\max(|M_g|_w,|M_g|_w^{-1})$, each local height differs from
$-\log|f_{\rm loc}|_w$ by at most $|\log|N|_w|$, off the support
of the divisor with equation $f_{\rm loc}$. The exception consists
of the three supports, the complements of the charts, and the zeros
and poles of all nonzero integer polynomials in $\boldsymbol\tau$
of degree $\le E_g$ and coefficient norm $\le2^{E_g}$.
These are the conventions of the source's \texttt{Presentation}
and \texttt{Presentation.exceptional}. In Theorem~\ref{lit:vojta} the
three number fields of the general statement are all $\Q$, hence its
root-discriminant logarithms vanish. The tolerance $1/4$ gives the base
$\lceil4\rceil+1=5$ in $E_g$. This explicit exceptional set is what
allows the later construction to distinguish individual ratio lines.

\subsection{Sun's prime, elliptic and square conditions}
The following are used from \cite{Sun}. The application has a single
varying integer index. We state Sun's assertions at that
specialization and identify the original statements.
Write $F=\Q(\sqrt2)$, $d_0=75-53\sqrt2$ and
$E:y^2=x_E^3-d_0^2x_E$. Conjugation of the curve and its points is
denoted by $\sigma$. Use $\rho=1/x_E$, $Z=-x_E/y_E$, and set both
values at the identity $O$ equal to zero.

\begin{theorem}[Cyclic image, {\cite[Lemma 2.1]{Sun}}]\label{lit:cyclic}
There exist an even integer $m>0$ and a point $P\in E(F)$ of infinite
order for which $[m]E(F)=\Z P$ and $v_w(Z(P))>1$ at every place $w$
above $2,7,11$, using $v_w(p)=1$. Every point of this image has an
affine preimage; for $O$ one can take $(0,0)$.
\end{theorem}

\begin{theorem}[Slope and prime supply,
 {\cite[Proposition 3.1, Lemma 3.3 and Appendix A]{Sun}}]\label{lit:slopes}
Start with a fixed integral solution of Sun's transformed equation
$q(\mathbf u,w)=0$ whose original last coordinate $\tau$ is nonnegative.
Set the integer indices equal to $\mathbf u$ and fix the resulting
positive scale $A=K^{48+24i}$ at an allowed integer $i\ge0$.
Write $t_0=\eta$, $t_1=\eta/A$,
$\mathcal J=\{\pm2^{30j}:0\le j\le5\}$,
$f(T)=\prod_{j=0}^5(T^2-2^{60j})$,
$J=\prod_{\nu=0}^1 f(t_\nu)/t_\nu^{14}$,
$M=8\prod_{3\le p\le1000}p$ over primes,
$\Lambda=(1+M\tau)(\eta^2+4)-1$, and $R=\Lambda/(1+\Lambda^2)$.
Infinitely many distinct rational $\eta$ with both slopes greater than
$100\cdot 2^{150}$ have the following properties simultaneously.
\begin{enumerate}
\item $J$ has square class $\prod_{i=1}^{24}p_i$, for distinct
$p_i\equiv1\pmod8$, $p_i\equiv3\pmod7$. There is one simple contact
for each slope and each mark. At its prime both slopes are units,
exactly its marked difference has valuation one, all the other
marked differences are units, and $R$ is a unit.
\item Write $p_i=a_i^2+b_i^2$ with $a_i$ odd and $b_i$ even and put
$d_i^\pm=(a_i\pm1)^2+b_i^2$, $D_i=\operatorname{lcm}(d_i^+,d_i^-)$.
At the two places above $p_i$ the two reduced curves have orders
$d_i^+,d_i^-$ in opposite order. There is an absolute positive
multiple $C_0$ of $14$ for which
$\gcd(\operatorname{lcm}_i d_i^+,\operatorname{lcm}_i d_i^-)\mid C_0$,
for every orientation of the odd coordinates; also $p_i\nmid D_j$ for
all $i,j$. Sun takes $C=154C_0$.
\item $\Lambda$ has square class $r q_*$ for distinct additional primes
$r,q_*\equiv1\pmod8$. At these two primes
$v(\Lambda)=v(R)=1$ and $J,1+J^2$ are units. With
$j_0=7\prod_i p_i$, each of $j_0,rq_*$ is a nonzero square modulo
every prime dividing the other.
\item The selected primes can exceed any fixed bound. For any prescribed
$L'>0$ one may also require $v_2(\eta),v_7(\eta)<-L'$ and
$\eta\equiv3\pmod{11}$.
\end{enumerate}
\end{theorem}

The existence of a constant $C_0$ is Sun's conclusion. Lemma~\ref{app:sieve} will give a numerical choice. Any particular
numerical choice must satisfy the uniform divisibility property.
The additional hypothesis on the transformed solution will be checked by
exhibiting it for each input $x\in\N$.

\begin{theorem}[Local comparison, {\cite[Lemma 4.2 and its proof]{Sun}}]
\label{lit:local}
Use Sun's selectors and trace from his formulas (4.3)--(4.6), with
their denominators nonzero, and impose his two nonzero square tests.
Take $N=[n]P$, $H=[h]P$, $U=[j]P$, $V=H-[C]P$, $W=U-[C]N$,
where $H,V\ne O$. Suppose that the candidate $u$ and the point $N$
are the same at every mark, so that each mark uses the list
\[
 \rho(H),\quad \rho(U),\quad \rho(V^\sigma),\quad \rho(W^\sigma),
 \quad Z(U)/Z(H)-u,\quad Z(W^\sigma)/Z(V^\sigma)-u.
\]
At every simple marked contact $p$ outside the fixed bad primes, with
$p\nmid C$ and $v_p(\Lambda)=0$, these six entries have positive
valuation at some common place over $p$, and $u$ is $p$-integral
with $u\equiv n\pmod p$. Here the bad primes include $2,7,11$, the
primes of bad reduction, and the primes dividing the nonzero marks or
the differences of distinct marks.
\end{theorem}

\begin{theorem}[Two square tests, {\cite[Proposition 4.1 and Appendix B]{Sun}}]
\label{lit:squares}
For $b,\Lambda\in\Q^\times$ define $\mathcal T(b,\Lambda)$ by the
existence of $s,t,z_*,z_0\in\Q$ such that $z_*z_0\ne0$ and
\[
 z_*^2=(1-b)(s^4-b^2)(t^4-b^2),\qquad
 \Lambda z_0^2=(s^2+b)(t^2+b).
\]
If $\mathcal T$ holds, $\Lambda>0$ and all negative prime valuations
of $b$ are even. For the sufficient direction assume $0<b<1$,
$v_2(b)\ge3$, and every negative valuation of $b$ is even. Let $j_0,k_0$
be the positive squarefree integer representatives of the classes of
$b,1-b$. Suppose $j_0$ has exactly one prime factor $7\bmod8$ and
all other prime factors $1\bmod8$, that $k_0>1$, and that
$\Lambda\in r q_*\Q^{\times2}$ with distinct primes
$r,q_*\equiv1\pmod8$. Require $j_0,k_0,rq_*$ pairwise coprime,
$j_0,rq_*$ each a square modulo every prime dividing the other,
and $k_0$ a square modulo $r$ and $q_*$. Then $\mathcal T(b,\Lambda)$ holds.
\end{theorem}

\begin{theorem}[Realizing the local tests,
 {\cite[Lemma 5.1 and proof of Proposition 5.2]{Sun}}]\label{lit:realize}
Take an integral solution as in Theorem~\ref{lit:slopes} with indices
equal to their candidates. Choose its slopes and sufficiently large
primes as in that theorem and require sufficiently deep poles at $2,7$.
One can choose $H,U$ in $\Z P$ with $H,V\ne O$ so that at every
contact prime all six entries for its chosen mark have positive valuation
at one place above it. For these choices the selectors and trace have
nonzero denominators and give $0<b<1$, $v_2(b)\ge3$, positive
valuation of $b$ at every $p_i$ and at $7$, and $b\equiv10\pmod{11}$.
At $r,q_*$, $b$ has valuation at least two. Its square class is
$j_0=7\prod_i p_i$.
\end{theorem}
The computations in Proposition 5.2 establish these arithmetic
conclusions whenever the chosen points pass the six tests at the
specified places. The exceptional polynomial in that proof is used
only in selecting a slope: once its restriction to the fixed line is
nonzero, finitely many slopes are excluded. This order of choice is
essential to fixing the exponent at $i=0$.

\begin{theorem}[Packing finite root choices,
 {\cite[Lemma 6.1]{Sun}}]\label{lit:pack}
Suppose a finite number of rational-function charts in free rational
coordinates allow successive choices of rational roots of monic
polynomials of bounded degrees. The coefficients at a stage may
depend rationally on choices already made, and there may be finitely
many tests of equality and nonvanishing. There is an effective
integer polynomial in the free coordinates and one further rational
coordinate whose rational projection expresses the existence of all
the root choices satisfying the tests.
\end{theorem}

\section{A height estimate valid on every comparison line}
\label{sec:guard}

There are twelve nonzero marks. The two further marks, zero and infinity,
account for primes dividing a numerator or denominator. Put
\[
 Y_0=2^{450},\quad \Sigma=\{p\text{ prime}:p\le Y_0\},\quad
 \mathcal J=\{\pm2^{30j}:0\le j\le5\},\qquad
 \mathcal M=\{0,\infty\}\cup\mathcal J .
\]
Throughout this section $(t_0,t_1)$ is a rational point with both
coordinates outside $\mathcal M$. Thus both coordinates are finite and
nonzero. Define
\begin{equation}\label{eq:hdef}
 H'=h(t_0)+h(t_1),\qquad
 N_\Sigma(t_0,t_1)=
 \sum_{\substack{p\notin\Sigma\\
      t_0\bmod p\,\in\mathcal M\bmod p\ {\rm or}\
      t_1\bmod p\,\in\mathcal M\bmod p}}\log p .
\end{equation}
Reduction takes place in $\mathbb P^1(\mathbb F_p)$. The use of a
union in the sum is important because one prime can meet several marks.
We use the constant $L=T_6(2\cdot10^{15})$ from
Theorem~\ref{lit:abc}. The height estimate in this section will supply
an additive surplus of $L$ for the later comparison.

\subsection{The estimate outside an explicit surface exception}

Use the functions $M_g,E_g$ of Theorem~\ref{lit:vojta} and define
\[
\begin{gathered}
 g=2048,\quad M_V=M_g,\quad E_V=E_g,\quad N_V=M_V^{28},\\
 C_V=E_V+6N_V+Y_0^2,\qquad B=16(C_V+L+1).
\end{gathered}
\]
For a polynomial $Q$ write $\|Q\|_1$ for the sum of the absolute
values of its coefficients. Define
\begin{equation}\label{eq:G}
 \mathcal B=\{Q\in\mathbb Z[X,Y]:Q\ne0,\ \deg Q\le B,\
                      \|Q\|_1\le 2^B\},\qquad
 G_0(X,Y)=\prod_{Q\in\mathcal B}Q(X,Y).
\end{equation}
This is a finite integer polynomial prescription. The coefficient
vectors have length $\binom{B+2}{2}$ and entries in $[-2^B,2^B]$.
Retain every vector with norm between $1$ and $2^B$, including
both signs. The product is nonzero since $\mathbb Z[X,Y]$ is an
integral domain.

\begin{lemma}\label{th:uniform}
For any pair as in \eqref{eq:hdef},
\begin{equation}\label{eq:vojta}
 G_0(t_0,t_1)\ne0
 \quad\Longrightarrow\quad
 N_\Sigma(t_0,t_1)\ge \tfrac{23}{2}H'+L .
\end{equation}
\end{lemma}
\begin{proof}
Apply Theorem~\ref{lit:vojta} to the smooth proper integral surface
$V=\mathbb P^1_{\mathbb Q}\times\mathbb P^1_{\mathbb Q}$.
Take $D$ to be the sum of the fourteen fibers in each direction over
$\mathcal M$. Fibers in the same direction are disjoint, and the two
fiber parameters are local coordinates at each crossing. Thus $D$
is reduced with simple normal crossings. Let $I$ be the sum of the two
fibers at infinity. The form $dt_0\wedge dt_1$ has divisor
$K_V=-2I$. The sections $1,t_0,t_1$ of $I$ have algebraically
independent ratios $t_0,t_1$, so $I$ satisfies the bigness requirement
with $k=1$.

On the four standard affine charts choose $z_\nu=t_\nu$ or
$z_\nu=1/t_\nu$ independently. Use $(t_0,t_1)$ as the transcendence
basis. For one coordinate put
\[
 f_0(T)=T\prod_{j=0}^5(T^2-2^{60j}).
\]
The equation of the marked divisor in this coordinate is $f_0(t)$
on the finite chart and $f_0(t)t^{-14}$ on the inverse chart. The
latter is a polynomial in $1/t$ with a simple zero at $1/t=0$.
The product of the two corresponding chart equations defines $D$.
For the infinity divisor in one coordinate the equations are $1$ and
$1/t$, respectively. Their two-coordinate product defines $I$, and
its inverse square defines $K_V$ as a Cartier divisor.

For any listed rational function $P(t_0,t_1)/Q(t_0,t_1)$, with
$P,Q$ integral and $Q\ne0$, one may use the polynomial relation
$Q(t_0,t_1)Z-P(t_0,t_1)$. Now
$\|f_0\|_1\le\prod_{j=0}^5(1+2^{60j})\le2^{906}$.
For each chart equation of $D$ the indicated relation therefore has
total degree at most $29$ and norm at most $1+2^{1812}$.
The coordinates, the local functions for $I,K_V$, the sections and the
coefficient $1$ of the form satisfy the same bounds directly from their
monomial expressions. There are four charts and two coordinates on each,
so the chart parameter is $(4-1)+2=5$. These bounds are within the
presentation limits $g,2^g$.

At any place $w$ of a number field use the local functions
\[
 \lambda_I=\sum_{\nu=0}^1\log\max(1,|t_\nu|_w),\quad
 \lambda_K=-2\lambda_I,\quad
 \lambda_D=14\lambda_I-\sum_{\nu=0}^1\log|f_0(t_\nu)|_w .
\]
Initially these expressions are written on the finite charts off the
respective supports. In a chart coordinate $z_\nu$, adding the logarithm
of the absolute value of the appropriate local equation to each
function gives $c\sum_\nu\log\max(1,|z_\nu|_w)$, with $c=1,-2,14$
respectively. This identity also gives the chart extension. If
$|z_\nu|_w\le\max(|M_V|_w,|M_V|_w^{-1})$ in both coordinates, the
absolute value of the difference from the negative log of the local
equation is at most $28|\log|M_V|_w|=|\log|N_V|_w|$.
This proves the required common modulus over every extension.

For rational points the product formula gives $h_I=H'$,
$h_K=-2H'$ and $h_D=14H'$. Write $t_\nu=u_\nu/v_\nu$ in lowest
terms with $v_\nu>0$. Homogenizing the one-coordinate equation to degree
$14$ yields
\begin{equation}\label{eq:mp}
 \lambda_{D,p}=m_p\log p,\qquad
 m_p=\sum_{\nu=0}^1
 v_p\!\left(u_\nu v_\nu\prod_{\theta\in\mathcal J}
                          (u_\nu-\theta v_\nu)\right).
\end{equation}
Indeed the homogeneous equation is $UV\prod_\theta(U-\theta V)$,
and at least one of $u_\nu,v_\nu$ is a $p$-adic unit. All factors in
\eqref{eq:mp} are nonzero integers. Truncation thus contributes $\log p$
if $m_p\ge1$ and zero otherwise. Taking $S=\Sigma\cup\{\infty\}$
gives precisely \eqref{eq:hdef}.

Our point is on every chosen chart, since $t_\nu$ is finite and nonzero.
It avoids $D$ and the supports of $I,K_V$. There are no poles of
polynomials in $t_0,t_1$ at such a point. Every nonzero polynomial
whose zero occurs in the exceptional set of Theorem~\ref{lit:vojta}
belongs to $\mathcal B$, since $E_V\le B$. Thus $G_0(t_0,t_1)\ne0$
permits the application. Using $\sum_{p\in\Sigma}\log p\le
Y_0\log Y_0\le Y_0^2$ and $\log N_V\le N_V$, the conclusion is
\[
 N_\Sigma(t_0,t_1)\ge(14-2-\tfrac14)H'-C_V
                         =\tfrac{47}{4}H'-C_V .
\]
If $H'\le4(C_V+L)$, the nonzero linear polynomial $v_0X-u_0$
has norm at most $2\exp(4(C_V+L))\le2^B$. It occurs in
\eqref{eq:G} and vanishes at the point. Hence nonvanishing gives
$H'>4(C_V+L)$, and the available term $H'/4$ absorbs $C_V+L$.
This proves \eqref{eq:vojta}.
\end{proof}

\subsection{Removing ratio-line factors and restoring the estimate}

The surface estimate alone does not give a witness on a prescribed
line. For example $X-10^{48}Y$ is a factor of $G_0$, and so $G_0$
vanishes identically when $(X,Y)=(t,t/10^{48})$. We give a single
replacement that treats every rational line above the largest ratio
of two nonzero marks.

Let $\mathcal R$ be the reduced positive fractions $a/b>2^{150}$
with $a,b\le2^B$. For each $Q\in\mathcal B$ divide out all factors
$bX-aY$ with $a/b\in\mathcal R$ and call the result $Q^\circ$.
One can take the fractions in increasing order and test for exact
division until the remainder is nonzero. Each successful division
lowers total degree by one, so there are at most $B$ such divisions
per polynomial. The quotients belong to $\mathbb Z[X,Y]$. Indeed, if
a rational quotient has least common denominator $d>1$, choose
$p\mid d$ and write $dQ=(bX-aY)L$ with $L$ integral. The left side
vanishes modulo $p$, whereas both factors on the right are nonzero
modulo $p$, by $\gcd(a,b)=1$ and minimality of $d$. This contradicts
the integral-domain property of $\mathbb F_p[X,Y]$.

If $Q(T,T/R)$ is identically zero at a positive ratio $R=a/b$ in
lowest terms, write $Q=\sum_d Q_d$ in homogeneous parts.
The coefficient of $T^d$ is $R^{-d}Q_d(R,1)$. Choose $Q_d\ne0$.
After removing a possible initial power of its argument,
$Q_d(X,1)$ is a nonzero integer polynomial with nonzero constant
coefficient and root $a/b$. To see the rational-root bound directly,
multiply the equation of degree $e$ by $b^e$ and reduce modulo $a$
and modulo $b$. Coprimality gives that $a$ divides the
constant coefficient and $b$ divides the leading coefficient.
Both coefficients have absolute value at most $2^B$.
Vanishing identically on the line is equivalent, by division in
$\mathbb Q[Y][X]$, to divisibility by $bX-aY$ in $\mathbb Q[X,Y]$.
It follows that each $Q^\circ(T,T/R)$ is nonzero for every rational
$R>2^{150}$.

With the same functions $M_g,E_g$ as above put
\[
 \begin{aligned}
 g_1&=16(B+2048),& M_1&=M_{g_1},& E_1&=E_{g_1},\\
 N_1&=M_1^{26},&
 C_1&=E_1+6N_1+Y_0^2+2B,&
 D_1&=16(C_1+12B+L+1).
 \end{aligned}
\]
Define the two integer polynomials
\begin{equation}\label{eq:all}
 U_{\mathrm{exc}}(T)=
 \prod_{v=1}^{2^{D_1}}\ \prod_{u=-2^{D_1}}^{2^{D_1}}(vT-u),
 \qquad
 G_{\rm all}(X,Y)=U_{\mathrm{exc}}(X)
                      \prod_{Q\in\mathcal B}Q^\circ(X,Y).
\end{equation}

\begin{theorem}\label{th:all}
For rational pairs as in \eqref{eq:hdef}, $G_{\rm all}(t_0,t_1)\ne0$
implies $N_\Sigma(t_0,t_1)\ge(23/2)H'+L$. For every rational
$R>2^{150}$, the restriction $G_{\rm all}(T,T/R)$ is a nonzero
polynomial.
\end{theorem}
\begin{proof}
Off the finitely many lines indexed by $\mathcal R$, none of the
deleted factors vanishes, so nonvanishing of $G_{\rm all}$ implies
nonvanishing of $G_0$. Lemma~\ref{th:uniform} applies.

Consider a line indexed by $R=a/b\in\mathcal R$ and write
$(t_0,t_1)=(t,t/R)$. The distinct parameter marks are $0,\infty$,
the twelve $\theta\in\mathcal J$ and the twelve $R\theta$.
Disjointness follows since $|\theta_1/\theta_2|\le2^{150}$ for
all $\theta_1,\theta_2\in\mathcal J$. Work on $\mathbb P^1_\mathbb Q$
with this reduced divisor $D_R$, the canonical divisor $-2\infty$ of
$dt$, and the big divisor $\infty$ with sections $1,t$. The
twenty-six distinct rational points form a simple normal-crossings divisor.
On the finite and inverse charts the equations of $D_R$ are, respectively,
\[
 f_R(t)=t\prod_{\theta\in\mathcal J}(t-\theta)
              \prod_{\theta\in\mathcal J}(bt-a\theta),
 \qquad t^{-26}f_R(t).
\]
The finite polynomial has degree $25$. Its leading coefficient is
nonzero, so the inverse-chart equation has a simple zero at infinity.
The finite polynomial has norm at most $2^{12B+1824}$, because
$\prod_\theta(1+|\theta|)\le2^{912}$ and
$b+a|\theta|\le2^B(1+|\theta|)$ for each mark.
Using the same polynomial relations as on the surface gives degree
at most $27$ and norm at most $1+2^{12B+1824}$. The other chart
functions, the coefficient $1$ of $dt$ and the sections satisfy these
bounds as well. Two charts with one coordinate give parameter $2$,
and $k=1$. Hence $g_1$ gives the required presentation bound.

Use
$\lambda_{D_R}=26\log\max(1,|t|_w)-\log|f_R(t)|_w$,
$\lambda_I=\log\max(1,|t|_w)$ and $\lambda_K=-2\lambda_I$.
After addition of the log of the norm of the chart equation, these
become $c\log\max(1,|z|_w)$ for $c=26,1,-2$, respectively,
with $z=t$ or $1/t$. Thus $N_1=M_1^{26}$ works at every place over
every number-field extension. The product formula gives the three
heights $26h(t),h(t),-2h(t)$.

Omit $S_R=\{\infty\}\cup\Sigma\cup\{p:p\mid ab\}$.
For $p\notin S_R$, $a$ and $b$ are units. In finite residue coordinates
the equations $bt=a\theta$ and $t/R=\theta$ are equivalent.
The reductions of $0,\infty$ are shared by $t$ and $t/R$.
Thus meeting $D_R$ is equivalent to either coordinate having marked
reduction. Each positive valuation is truncated to one, so
collisions modulo $p$ preserve the count. It follows that
$N^{(1)}_{S_R}(D_R;t)\le N_\Sigma(t,t/R)$. The additional omitted
primes cost at most $\log(ab)\le2B\log2\le2B$.

The point avoids all three supports and belongs to both charts by our
original exclusions. A polynomial in the transcendence basis $t$ has
no finite pole. If it has degree at most $E_1$ and norm at most
$2^{E_1}$, every nonzero rational root in lowest terms has numerator
and denominator of absolute value at most $2^{E_1}$, by removing
initial powers of $t$ and applying the rational-root theorem. Since
$D_1\ge E_1$, such a root, and also zero, is excluded by
$U_{\rm exc}(t)\ne0$. All hypotheses of Theorem~\ref{lit:vojta}
on the parameter line are now verified. It yields
\[
 N_\Sigma(t,t/R)\ge (26-2-\tfrac14)h(t)-C_1
                         =\tfrac{95}{4}h(t)-C_1 .
\]
In addition $U_{\rm exc}(t)\ne0$ forces $h(t)>D_1\log2$.
Since $h(R)\le B\log2\le B$ and $12\log2>1$,
\[
 \tfrac34 h(t)>C_1+\tfrac{23}{2}h(R)+L .
\]
In reduced integer coordinates multiplication of fractions gives
$h(t/R)\le h(t)+h(R)$ by bounding the numerator and denominator
before cancellation. Thus $H'\le2h(t)+h(R)$, and the two inequalities
give the asserted bound. Finally the restriction of \eqref{eq:all}
is a product of the nonzero polynomial $U_{\rm exc}(T)$ and the
nonzero restrictions of the $Q^\circ$. It is nonzero in $\mathbb Q[T]$.
\end{proof}

For $K\ge10$, one has $K^{48}\ge10^{48}>2^{150}$, since
$10^{16}>2^{50}$. In particular the theorem applies to each fixed
line $A=K^{48}$ at index $i=0$. On that line the height estimate
excludes only finitely many parameter values through the condition
$G_{\rm all}(t,t/A)\ne0$. This finite set can be avoided when the
slopes are selected from Theorem~\ref{lit:slopes}.

\section{Why rational witnesses force a nonnegative integer}\label{sec:sound}

Suppose $x\in\Q$ satisfies $\mathcal C(x)$ from Section~\ref{sec:query}.
Write $N=[n]P$ with $n\in\Z$, put $H_*=\max_{1\le j\le10}h(r_j)$, and keep $H'=h(t_0)+h(t_1)$. For a rational number $u/v$ written in lowest terms with $v>0$, $h(u/v)=\log\max(|u|,v)$; in particular $h(0)=0$.

The following count specializes the multiplicity argument of
\cite[Lemma~2.3]{Sun}. The positive additive term comes from
Theorem~\ref{th:all}.

\begin{lemma}[Counting simple contacts]\label{lem:simple}
Let $\mathcal S$ be the set of primes $p\notin\Sigma$ at which exactly one of the twenty-four marked differences $u_\nu-a v_\nu$ has valuation one and every other factor in \eqref{eq:mp} is a unit. Put $S_0=2\sum_{a\in\mathcal J}\log(1+|a|)$. Then
\[
 \sum_{p\in\mathcal S}\log p\ \ge\ 7H'+2L-S_0,\qquad S_0<3000 .
\]
\end{lemma}
\begin{proof}
Write $t_\nu=u_\nu/v_\nu$ in lowest terms. Its nonzero numerator and denominator have absolute values at most $\exp h(t_\nu)$, and each $|u_\nu-av_\nu|\le(1+|a|)\exp h(t_\nu)$. Taking the logarithm of the absolute value of the product of the integer factors in \eqref{eq:mp} gives $\sum_p m_p\log p\le14H'+S_0$. For every nonnegative integer $k$ one has $\mathbf1_{k=1}\ge2\mathbf1_{k>0}-k$. Apply this to $m_p$ outside $\Sigma$. By the guard and Theorem~\ref{th:all}, $N_\Sigma\ge(23/2)H'+L$. Thus the primes of multiplicity one have weight at least $2N_\Sigma-14H'-S_0\ge9H'+2L-S_0$. Those meeting $0$ or $\infty$ divide $u_0v_0u_1v_1$ and have weight at most $2H'$. The remaining primes are exactly $\mathcal S$. Finally $S_0\le4\sum_{j=0}^5(1+30j)\log2<3000$.
\end{proof}

\begin{lemma}[One numerator for every mark]\label{lem:numerator}
If $\delta=-x^2-n\ne0$, then
\begin{equation}\label{eq:key}
 7H'+2L-S_0\ \le\ h(\delta)+2h(\Lambda).
\end{equation}
\end{lemma}
\begin{proof}
Fix $p\in\mathcal S$ with $v_p(\Lambda)=0$. Both slopes are units. Exactly one marked difference has valuation one, so $v_p(J)=1$ and this is a simple marked contact in Theorem~\ref{lit:local}. Section~\ref{sec:query} places the primes of bad reduction, $2,7,11$, the divisors of $C$, and the primes of the marks and their nonzero differences in $\Sigma$. The denominators and the two terminal tests satisfy all their guards by $\mathcal C(x)$. The image condition gives $H,U,N\in\Z P$, $H,V\ne O$, and every mark uses the same $N=[n]P$ and candidate $-x^2$. Theorem~\ref{lit:local} therefore gives $v_p(-x^2)\ge0$ and $-x^2\equiv n\pmod p$.

The local mechanism is worth making explicit. At $p$ exactly one $S_a$ reduces to one. At any place above $p$ the gate $\mathcal B(\xi)$ reduces to one if $v(\xi)>0$ and to zero otherwise, since $p$ is unramified and $v(154J)=1$. If no place passed all six tests, $v_p(\Theta)\ge1$. With $r_0=v_p(R)=-v_p(1+\Lambda^2)\le0$, the summands of $B_*$ would then have respective valuations at least two and exactly $1+r_0$. This would give $v_p(b)=1+4r_0-2(1+r_0)=-1+2r_0$, an odd negative valuation prohibited by Theorem~\ref{lit:squares}. At a place passing all six tests, $H,U,V^\sigma,W^\sigma$ lie in their formal groups. Write $H=[h]P$, $U=[j]P$ and $u=-x^2$. The two parameter ratios in $\mathcal D$ are $u+e,u+e'$, respectively, before subtracting $u$, with $e,e'$ in the maximal ideal $\mathfrak m$. For an integer $k$ and a formal point $S$, the formula $Z([k]S)=Z(S)(k+\epsilon)$ holds with $\epsilon\in\mathfrak m$, including $S=O$. Apply it to $[h]U=[j]H$ and $[h-C]W^\sigma=[j-Cn]V^\sigma$. After division by $Z(H),Z(V^\sigma)$ we obtain
\[
 (h+\alpha)(u+e)=j+\beta,\qquad
 (h-C+\alpha')(u+e')=j-Cn+\beta',
 \qquad \alpha,\beta,\alpha',\beta'\in\mathfrak m .
\]
Subtracting leaves $(C+\alpha-\alpha')u=Cn+\epsilon'$ with $\epsilon'\in\mathfrak m$, since $h,h-C$ are integral. The multiplier on $u$ is a unit. Thus $u$ is integral there and reduces to $n$; as $u,n$ are rational this proves the assertion at $p$.

Write $\delta=a_\delta/b_\delta$ in lowest terms with $b_\delta>0$. As $n$ is integral, $p\mid a_\delta$. All successful contacts divide this same nonzero integer, of either sign. Their total weight is bounded by $\log|a_\delta|\le h(\delta)$. The omitted primes with $v_p(\Lambda)\ne0$ divide the numerator or denominator of the nonzero rational $\Lambda$ and hence have weight at most $2h(\Lambda)$. The previous lemma gives \eqref{eq:key}.
\end{proof}

We give the constants in the sum-of-powers estimate of
\cite[Lemma~2.2]{Sun} for the recursion used here. The choice of
twelfth powers makes the primitive radical estimate strong enough to
retain each of the ten input heights.

\begin{lemma}[Amplifying the height of the inputs]\label{lem:amplification}
With the scale and the recursion of Section~\ref{sec:query},
\begin{equation}\label{eq:amp}
 H_*\ \le\ \frac{H'}{49152}+\frac32\log L+1.
\end{equation}
\end{lemma}
\begin{proof}
Take two rational numbers $a/d,b/d$ over their least common positive denominator, so $\gcd(a,b,d)=1$. Write their sum of twelfth powers as $j/k$ in lowest terms, $k>0$. We first show that each input height is at most $h(j/k)+(\log L)/6$. If a summand is zero then $h(j/k)$ is twelve times the height of the other input, which proves this claim. Otherwise $j>0$, and
\[
 k a^{12}+k b^{12}=j d^{12} .
\]
Let $g$ be the gcd of these three positive terms. If a prime divides both $a,b$, it does not divide $d$ and $v_p(g)\le v_p(j)$. At every other prime, $v_p(g)\le v_p(k)$. Hence $g\mid jk$. Division by $g$ gives relatively prime positive summands, so Theorem~\ref{lit:abc} applies. With $D=\max(|a|,|b|,d)$ the largest primitive term is at least $D^{12}/(jk)$, since $j d^{12}=k(a^{12}+b^{12})\ge D^{12}$. The radical of the primitive product is at most $jk\,|ab|d\le jk D^3$, as division creates no prime factors. Therefore
\[
 \frac{D^{12}}{jk}\le L(jkD^3)^2,\qquad
 \log D\le\frac16\log L+\frac12\log(jk)\le\frac16\log L+h(j/k).
\]
Both input heights are at most $\log D$. Applying the claim successively to $T_i=T_{i-1}^{12}+r_i^{12}$, $i=10,9,\ldots,2$, bounds every $h(r_i)$, including $h(r_1)=h(T_1)$, by $h(T_{10})+9(\log L)/6$.

Write $T_{10}=a/b$ in lowest terms, $b>0$. The numerator $10b^{1024}+164a^{1024}$ and denominator $b^{1024}+a^{1024}$ of $K$ have gcd dividing $154$. Indeed, a common divisor divides their difference after subtracting ten times the denominator, namely $154a^{1024}$, and the denominator is coprime to $a$. The denominator before reduction is at least $\max(|a|,b)^{1024}$. It follows that $h(K)\ge1024h(T_{10})-\log154$. Since $t_0/t_1=A=K^{48}$, we have $48h(K)=h(A)\le H'$. Substitution gives \eqref{eq:amp}, using $\log154/1024<1$.
\end{proof}

\begin{proposition}[Soundness]\label{prop:sound}
Every rational input satisfying $\mathcal C(x)$ belongs to $\N$.
\end{proposition}
\begin{proof}
Suppose first $\delta\ne0$. Let $x=a/b_x$ and $\eta=p_0/q_0$ in lowest terms with positive denominators. Before cancellation the numerator of $\Lambda$ is $(b_x+Ma)p_0^2+(3b_x+4Ma)q_0^2$ and the denominator is $b_x q_0^2$. The triangle inequality bounds the absolute values of both by $(5M+4)\exp(h(x)+2h(\eta))$. Because $r_7=-x^2$ one has $2h(x)\le H_*$, giving
\[
 2h(\Lambda)\le4H'+H_*+2\log(5M+4).
\]
Lemma~\ref{app:index} gives $h(n)\le H_*+1$, also for $N=O$. Putting rationals over a common denominator gives $h(y+z)\le h(y)+h(z)+\log2$. Consequently $h(\delta)\le2h(x)+h(n)+\log2\le2H_*+2$. Substitution in \eqref{eq:key} yields
\begin{equation}\label{eq:up}
 3H'+2L\le3H_*+B_0,\qquad B_0=S_0+2\log(5M+4)+2<18000.
\end{equation}
For the numerical inequality it suffices to use $S_0<3000$, $M\le8\cdot1000^{1000}$ and $5M+4<9M$. Combining \eqref{eq:up} with \eqref{eq:amp} now gives
\begin{equation}\label{eq:obstruction}
 (3-3/49152)H'\ \le\ \tfrac92\log L+18003-2L\ <\ -L .
\end{equation}
Indeed $L\ge65536$, $\log L\le L/16$ in this range, and $18003<L/2$. This contradicts $H'\ge0$. Thus $\delta=0$, so $x^2=-n\in\Z$. The reduced denominator of $x^2$ is $b_x^2$ and therefore $b_x=1$. Finally Theorem~\ref{lit:squares} gives $\Lambda>0$ from the two terminal nonzero square tests. Any integer $x\le-1$ would have $1+Mx<0$, whence $\Lambda=(1+Mx)(\eta^2+4)-1<0$. This proves $x\in\N$.
\end{proof}

\section{Realizing the witnesses for each nonnegative integer}\label{sec:completeness}

\begin{proposition}[Completeness]\label{prop:complete}
For every $x\in\N$ the rational conditions $\mathcal C(x)$ have a
simultaneous solution at exponent $48$, including when $x=0$.
\end{proposition}
Fix $x\in\N$. The following three steps prove the proposition. Integers used to select points or primes in the proof do not become variables of the defining equation.

\subsection{Fixing the scale before choosing a slope}
Set $n=-x^2$, $N=[n]P$, $\mathbf u=(n,0,0)$ and $w=x$.
These are the index and candidate data of the transformed equation: $q(\mathbf u,w)=n+w^2=0$ and its last original coordinate is $\tau=w=x\ge0$. Both unused index points are $O$. In particular $T_{10}$, $K$ and $A$ are now fixed rational numbers, independent of $\eta,H,U$. We take $i=0$ for every input.

We check the arithmetic of this scale used in the proof of Sun's slope theorem. Write $T_{10}=a_0/b_0$ in lowest terms with $b_0>0$. Then
\[
 K=10+\frac{154a_0^{1024}}{a_0^{1024}+b_0^{1024}},\qquad A=K^{48}=e/d,\qquad (e,d)=1,\quad e,d>0.
\]
Thus $10\le K<164$, $A\ge10^{48}>2^{150}$, and $e,d$ are forty-eighth powers, in particular squares. An odd prime $p$ in the denominator of $K$ divides $a_0^{1024}+b_0^{1024}$ and divides neither $a_0$ nor $b_0$. Consequently $(a_0/b_0)^{1024}=-1$ in $\mathbb F_p$ and $a_0/b_0$ has order exactly $2048$. This gives $p\equiv1\pmod {2048}$. At $2$ the displayed denominator is odd unless $a_0,b_0$ are both odd; in that case their even powers are $1\bmod 8$, so the denominator has valuation one, cancelled by the factor $154$. Thus $d$ is odd. At $7,11$ the displayed denominator is a unit by the same order argument and $K\equiv10$. Since $10^6\equiv1\pmod7$ and $10\equiv-1\pmod{11}$, we have $A\equiv1$ at both primes. Also $d\equiv1\pmod{56}$ since $d$ is a forty-eighth power prime to $14$.

Sun's positive coefficients here are $U_0=1+Mx$ and $V'_0=4U_0-1$. They are odd and relatively prime, $U_0\equiv1\pmod8$, and $U_0\equiv1,\ V'_0\equiv3$ at every odd prime up to $1000$. Every prime factor of $U_0$ or $d$ is consequently greater than $1000$. For a positive mark $m'=2^{30j}$ the two integers $U_0(m')^2+V'_0$ and $U_0e^2(m')^2+V'_0d^2$ are units at $7,11$: $m'\equiv1$ at both primes and $e/d\equiv1$. The positive lines from the two slopes are distinct because $A>2^{150}$, the greatest positive mark, while the smallest is $1$. These verifications identify the arithmetic data in \cite[Lemma~3.3]{Sun}.

Apply Theorem~\ref{lit:slopes} to this integral solution and this $A$. Require all its primes above the fixed exceptional primes, including $\Sigma$ and the prime factors of $C$, and require $v_2(\eta),v_7(\eta)$ sufficiently negative that both $\nu_i=-v_p(t_i)$ are at least two at $p=2,7$. This is possible since $\nu_1-\nu_0=v_p(A)$ is fixed. The resulting slopes are still infinite in number. Theorem~\ref{th:all} gives $G_{\rm all}(T,T/A)\ne0$ as a polynomial in $T$, so only finitely many of them violate $G_{\rm all}(t_0,t_1)\ne0$. Fix any remaining slope. We have $t_i>100\cdot2^{150}$, $\Lambda=U_0\eta^2+V'_0>0$ and $f(t_i)>0$, proving the rest of the slope guard.

\subsection{One common multiple at the twenty-four contacts}
At the contact primes use the orders $d_i^{\pm}$ of Theorem~\ref{lit:slopes}. Put $L_+=\operatorname{lcm}_i d_i^+$ and $L_-=\operatorname{lcm}_i d_i^-$. Their gcd divides $C_0$ and hence $C$. The two congruences $h\equiv0\pmod{L_+}$ and $h\equiv C\pmod{L_-}$ therefore have a common solution; adding multiples of $\operatorname{lcm}(L_+,L_-)$ gives one with $h>C$. Take
\[
 H=[h]P,\qquad U=[n]H,\qquad V=[h-C]P,\qquad W=U-[C]N=[n]V.
\]
All the points lie in $\Z P=[m]E(F)$ by Theorem~\ref{lit:cyclic}. The points $H,V$ are nonzero and of infinite order. Their affine abscissae and ordinates are nonzero since an ordinate of zero gives a point of order two and an abscissa of zero on this curve forces the ordinate to vanish. The same applies to their conjugates. The points $N,U,W$ are likewise of infinite order when $n\ne0$, and are $O$ when $n=0$, with $Z(O)=\rho(O)=0$. These facts justify every elliptic denominator in $\mathcal D$.

Fix a contact prime $p=p_i$ and its mark $a$. It splits in $F$, and both reduced curves have good reduction. At the place where $\#E(\mathbb F_p)=d_i^+$, the conjugate curve has order $d_i^-$. The congruences for $h$ imply that $H$ and $V^\sigma$ both reduce to $O$ there. So do $U=[n]H$ and $W^\sigma=[n]V^\sigma$. Near $O$, $Z=-x_E/y_E$ is the integral formal parameter, $\rho=1/x_E$ vanishes there, and multiplication by the integer $n$ has expansion $[n](Z)=nZ+O(Z^2)$ with integral coefficients \cite[proof of Lemma~5.1]{Sun}. Thus the first four entries of $\mathcal D$ vanish in the residue field and the last two reduce to $n+x^2=0$. For $n=0$ their numerators are identically zero. This proves that the six entries have positive valuation at one common place for every contact. The single choice $U=[n]H$ works because all marks have the same index on the integral input.

\subsection{Real and local checks for the two terminal equations}
We give the calculations for this choice of points, following \cite[proof of Proposition~5.2]{Sun}. Since the slopes exceed $100\cdot2^{150}$, $0<f(t_i)<t_i^{12}$, $0<J<1/(t_0t_1)^2<10^{-4}$, and $g_a^2>1$. Thus $0<S_a\le11J$, and $0<\mathcal B(\xi)\le1$ at each real embedding of $F$. This proves that the selector and coordinate-test denominators are nonzero. Taking the two embeddings in the definition of the trace gives
\[
 \Theta\ge2(1-11J)^{12}\ge2(1-132J)>1.
\]
As $0<R=\Lambda/(1+\Lambda^2)\le1/2$, we have $B_*>1$ and $0<b\le112J/16<1$. In particular $J,\Lambda,R,B_*$ and every denominator in these rational functions are nonzero.

At a contact $p_i$ the simple marked difference is the only one with positive valuation, $v_p(J)=1$, and $R$ is a unit. Thus $S_a\equiv1$ for the selected mark and the other selectors reduce to zero. Since $p\nmid154$, at either place $v(154J)=1$ whereas $v(\xi^4)$ is a multiple of four or infinity. There is no cancellation; $\mathcal B(\xi)$ reduces to one for $v(\xi)>0$ and to zero otherwise. The selected place therefore gives $\Psi\equiv1$, and the other gives $0$ or $1$. It follows that $\Theta\equiv1$ or $2\pmod p$. As $p>2$, $B_*$ is a unit and $v_p(b)=1$.

At $p=2,7$ put $D=\nu_0+\nu_1$. Since all marks are integral and $v_p(t_i)=-\nu_i<0$, every difference $t_i-a$ has valuation $-\nu_i$. Hence $v_p(J)=2D$, $v_p(g_a)=-D$ and $v_p(S_a)=4D$. Also $v_p(\Lambda)=-2\nu_0$ because $U_0$ is a unit and $V'_0$ is integral, so $v_p(R)=2\nu_0$. At each place of $F$ above $p$, normalize valuations by $v(p)=1$. The valuation of $154J$ is the odd integer $1+2D$, while $4v(\xi)$ is an even integer or infinity because the ramification index is at most two. This proves integrality of all $\mathcal B(\xi)$. Every factor in $\Psi$ is then $1$ modulo terms of valuation at least $4D$. The same holds for $\Psi^\sigma$, so $v_p(\Theta-2)\ge4D$. The term $11RJ/(1+J^2)$ has valuation $2\nu_0+2D>2$. We obtain $v_2(B_*)=2$, $v_7(B_*)=0$, and substitution in $b=112JR^4/B_*^2$ gives $v_2(b)\ge3$ and $v_7(b)>0$.

At $11$, $t_0\equiv t_1\equiv3$ and every positive mark reduces to one. Hence $g_a$ is a unit, $J\equiv8^{12}/3^{28}\equiv4$, and each $S_a$ is zero modulo $11$. Again $v(154J)=1$ cannot equal $4v(\xi)$, so all $\mathcal B(\xi)$ are integral. We find $\Theta\equiv2$, $\Lambda\equiv1$, $R\equiv1/2$, $1+J^2\equiv6$, $B_*\equiv4$ and $b\equiv10\pmod{11}$. The residue of $1-b$ is $2$, a nonsquare modulo $11$.

At either additional prime $p=r,q_*$ we have $v_p(R)=1$ and $J,1+J^2$ units. The second summand of $B_*$ has valuation one, whereas its first summand has even or infinite valuation. Consequently $v_p(B_*)\le1$, $v_p(b)=4-2v_p(B_*)\ge2$, and $1-b$ reduces to one at both primes.

It remains to pass from valuations to the hypotheses of Theorem~\ref{lit:squares}. Let $j_0,k_0$ be the positive squarefree integer representatives of $b,1-b$. Since $112=16\cdot7$ and $R^4/B_*^2$ is a rational square, the slope theorem gives $j_0=7\prod_i p_i$. It has exactly one prime factor $7\bmod8$, namely $7$, and its other factors are $1\bmod8$. Every prime where $b$ has odd valuation divides $j_0$, and we proved $v_p(b)>0$ at each of those primes. Hence every negative valuation is even, and each $p\mid j_0$ gives $1-b\equiv1\pmod p$, proving $\gcd(j_0,k_0)=1$. The test at $11$ implies $k_0>1$. The classes $\Lambda\in rq_*\Q^{\times2}$, $r\ne q_*$, $r,q_*\equiv1\pmod8$, the coprimality $\gcd(j_0,rq_*)=1$ and the required mutual nonzero square residues come from Theorem~\ref{lit:slopes}. Finally write $1-b=k_0c^2$ for $c\in\Q^\times$. At $p=r,q_*$ its valuation is zero, so squarefreeness gives $p\nmid k_0$ and $v_p(c)=0$. As $1-b\equiv1\pmod p$, $k_0\equiv c^{-2}$ is a nonzero square at both primes. This checks pairwise coprimality and the remaining square residues. Together with the real inequalities and the bound at $2$, these are all of Sun's sufficient conditions. Theorem~\ref{lit:squares} supplies $s,t,z_*,z_0\in\Q$ satisfying the terminal equations and $z_*z_0\ne0$.

For $x=0$ the construction has $n=0$, $N=U=W=O$, $T_{10}=0$ and $A=10^{48}$. Here $H,V$ still have infinite order, and all differences and indices used above remain well defined. Thus this same construction includes the endpoint and realizes every $x\in\N$. \hfill$\square$

\section{The defining polynomial}\label{sec:polynomial}
The rational conditions in Section~\ref{sec:query} have auxiliary points,
denominators and two named square roots. Theorem~\ref{lit:pack}
will replace their finite root choices with one rational variable.
We write $\mathcal C(x)$ for the existence of a simultaneous solution
of those conditions.
\subsection{The five finite root choices}

For each of $N,H,U$ choose an affine preimage under $[m]$,
with abscissa $a_j+b_jr$ ($1\le j\le3$). The identity also has this
representation because $m$ is even and $(0,0)$ is a preimage. Expand
$(a_j+b_jr)^3-d_0^2(a_j+b_jr)=e+gr$, with $e,g\in\Q$.
\begin{lemma}\label{lem:ordinates}
For a prescribed abscissa $a_j+b_jr$ the possible ordinates can be
specified by a single rational root of degree at most four, on finitely
many charts.
\end{lemma}
\begin{proof}
For $g\ne0$ adjoin a rational root $c$ of
$c^4-ec^2+g^2/2=0$ and use the ordinate $c+(g/(2c))r$.
For $g=0$ take the two branches $c^2=e$ with ordinate $c$, and
$c^2=e/2$ with ordinate $cr$. These formulas include the zero ordinate.
Indeed, writing the ordinate $c+c'r$ gives $e=c^2+2c'^2$ and
$g=2cc'$. When $g\ne0$, $c$ cannot vanish and substitution of
$c'=g/(2c)$ yields the quartic; conversely each of its roots
reconstructs the ordinate. When $g=0$ at least one of $c,c'$ is zero,
which gives exactly the other two charts. At $e=g=0$ a repeated
description of the same ordinate does not change an existential condition.
\end{proof}
 Obtain the points and
fixed multiples by the group law, branching on the identity, opposite
points and doubling where necessary. For a fixed choice of these operations use left-to-right binary
doubling and addition for integer multiples, with the identity first,
then the opposite, doubling and distinct-abscissa branches. The
ordinary affine addition with slope \(l\) has output
\(x_3=l^2-x_1-x_2\), \(y_3=l(x_1-x_3)-y_1\). Use slope
\((y_2-y_1)/(x_2-x_1)\) at distinct abscissas and
\((3x_1^2-d_0^2)/(2y_1)\) for doubling.
These formulas are the group law on the nonsingular model \cite[Chapter III, Section~2]{Silverman}. Test nonvanishing in $F$ by the rational norm. Adjoin the two final square roots on their indicated
charts, dividing the second radicand by $\Lambda$.

\subsection{One rational root for all five choices}
The hypothesis of Theorem~\ref{lit:pack} on the free coordinates holds
with $(x,a_1,b_1,a_2,b_2,a_3,b_3,\eta,s,t)$. We have three monic
equations of degrees at most four and two of degree two. Each group
operation and comparison is a rational function on a finite list
of charts, including the identity cases. A nonzero rational pair in
$F$ has nonzero norm since $\sqrt2$ is irrational. In these computations
conjugation acts on the basis $1,r$ and fixes the two symbols
representing the rational components. Thus norm tests are exact at
every rational choice of ordinates.

We give the coefficient prescription from \cite[Lemma~6.1]{Sun}
and explain why it works after specialization. On each chart start with $\Q$ at a
specialization of the free coordinates, and successively adjoin the
squarefree parts of the monic root polynomials. Take the squarefree
part by the Euclidean algorithm with the derivative. At each coefficient
whose invertibility is needed, split the current reduced finite algebra
using the kernel and image of its multiplication matrix. The kernel
is the factor where the coefficient vanishes and the image is the
factor where it is invertible. Perform the equality and nonzero tests
in the same way, keeping the required factors. Branch symbolically by
zero and nonzero minors in these computations, choosing independent
columns in increasing index order for bases. This gives rational
function coefficients on finitely many charts. The dimensions are at
most $4^3\cdot2^2=256$. To justify this procedure, over a field of characteristic zero
$f/\gcd(f,f')$ has the same roots as $f$ and its quotient algebra
is a product of fields by the Chinese remainder theorem. Thus at
each step the algebra is a product of fields, and multiplication by
a coefficient has precisely the zero and invertible components asserted
above. Inductively a homomorphism to $\Q$ specifies the preceding
choices of rational roots and the image of the new root, while a test
discards exactly the components on which it fails. The induction begins
with $\Q$ itself. This handles repeated roots also when they occur only
at a special value of the free coordinates.

Discard dimension zero. On a branch of dimension $d$ with basis
$e_1,\ldots,e_d$, take the characteristic polynomial of multiplication
by $\sum_{j=1}^d k^{j-1}e_j$ for $1\le k\le1+(d-1)\binom d2$.
Keep the branches of nonzero discriminant. Two different geometric
points have equal evaluations for at most $d-1$ such integers $k$,
so some $k$ separates every pair. A rational root then corresponds
to a unique geometric point fixed by Galois. Include both this
primitive element and its translate by $1$ to ensure the availability
of a nonzero rational root.

\begin{example}
For the choices $u^2=2$ and $v^2=2$, the expression $u-v$ takes the
rational value zero at two geometric solutions, although neither
coordinate is rational. The expression $u+2v$ takes the four distinct
values $\sqrt2,-\sqrt2,3\sqrt2,-3\sqrt2$. Its characteristic polynomial
$(T^2-2)(T^2-18)$ has no rational root, as required.
\end{example}

\subsection{Clearing all denominators without a further witness}
Order the free coordinates as \(x,a_1,b_1,a_2,b_2,a_3,b_3,\eta,s,t\).
Use lexicographic monomial order, reduced rational functions with
monic denominators over \(\Q\), and the first available nonzero pivot
in Gaussian elimination, scanning rows then columns. For kernels use
the free columns in the order of the reduced row-echelon form. In a root
extension use ascending powers of the root times the previous ordered basis.
Take the product of coefficient denominators
as a common denominator and keep every indicated chart. On each resulting branch $\beta$, write its monic characteristic
polynomial as $p_\beta(X)=X^d+\sum_{j=1}^d (n_j/b_0)X^{d-j}$
with a common denominator $b_0$. Let $D_\beta$ be the product of the
nonzero guards after clearing denominators, including $b_0$ and all
other denominators, and let $E_{\beta,k}$ be the cleared equality
polynomials. Define
\begin{gather}
 \Phi_\beta(Y)=1+\sum_{j=1}^d n_j b_0^{2j-1}D_\beta^jY^j,\nonumber\\
 \mathcal P(x;a_1,b_1,a_2,b_2,a_3,b_3,\eta,s,t,Y)=
 c_{\rm den}\prod_\beta\left(\Phi_\beta(Y)^2+\sum_k E_{\beta,k}^2\right).
 \label{eq:membershippoly}
\end{gather}
Here $c_{\rm den}$ is the least positive common denominator of the coefficients
of the product. Empty guard products and empty sums are one and zero
respectively. This specifies an integer polynomial by finite operations.

\begin{proof}[Proof of Theorem~\ref{th:main}] A failed guard makes
$\Phi_\beta=1$. When $b_0D_\beta Y\ne0$, one has
$\Phi_\beta(Y)=(b_0^2D_\beta Y)^d p_\beta(1/(b_0^2D_\beta Y))$.
Conversely, for a nonzero root $\alpha$ in a retained branch take
$Y=1/(b_0^2D_\beta\alpha)$. A sum of rational squares vanishes only
when every summand vanishes. A product vanishes only when a factor
does, so using the same $Y$ in different factors gives precisely their
disjunction. Hence the projection is $\mathcal C(x)$, which equals
$x\in\N$ by Propositions~\ref{prop:sound} and \ref{prop:complete}.
There are six abscissa coordinates, the slope $\eta$, the two terminal
variables $s,t$ and the one common root $Y$. Finally for $x=a/b$
in lowest terms with $b>0$, $a^2/b^2$ is still in lowest terms.
It belongs to $\N$ exactly when $b=1$. Substituting $x^2$ for the
free argument in \eqref{eq:membershippoly} therefore defines $\Z$ with
the same ten witnesses.
\end{proof}

\subsection{Consequence for Hilbert's tenth problem}
For completeness, the reduction supplied by this particular equation
can be written in one line. If $f\in\Z[X_1,\ldots,X_k]$, the polynomial
\[
 f(X_1,\ldots,X_k)^2+
 \sum_{j=1}^k\mathcal P(X_j^2;\mathbf Y_j)^2 ,
 \qquad \mathbf Y_j=(Y_{j,1},\ldots,Y_{j,10}),
\]
has a rational zero precisely when $f$ has an integer zero. In fact all
summands must vanish at a rational zero, so the main theorem puts every
$X_j$ in $\Z$. For an integer zero, take the ten witnesses independently
in each block. This is an effective reduction, with $11k$ rational
variables for an input in $k$ integer variables. The fixed ten-witness
bound measures the cost of testing one input coordinate for membership.

\paragraph{Acknowledgment.}
OpenAI's ChatGPT assisted in developing this specialization, checking
the calculations, and drafting the exposition.

\appendix

\section{Numerical certificates for the elliptic point and the sieve}
\label{app:data}

This appendix verifies the choices of $P,m,C$ in the rational equation.
We first certify a generator of a rank-one group. We then extract a
numerical value of the absolute constant in Sun's prime theorem. The
large-box thresholds in that theorem may depend on the input. They do
not enter the coefficients of the defining equation.

\subsection{The point and its index height}
Put $r=\sqrt2$, $a=3-r$, $\lambda=3-2r$, and write
\[
 E_a:y^2=x^3-a^2x,\qquad Q=(1+r,2r).
\]
Both embeddings of $a$ are greater than one. The unit $\lambda$ satisfies
$a\lambda^2=75-53r=d_0$. Thus $(x,y)\mapsto(\lambda^2x,\lambda^3y)$
is an $F$-isomorphism from $E_a$ to $E$. Under it $Q$ maps to $Q_0$.

\begin{quotedresult}[Rank and good reduction]
Sun's descent in \cite[Lemma 2.1]{Sun} proves
$\operatorname{rank}E(F)=1$. At a prime of good reduction the
prime-to-residue-characteristic torsion embeds in the reduced elliptic
curve \cite[Chapter VII, Proposition 3.1]{Silverman}.
\end{quotedresult}

\begin{quotedresult}[Absolute and canonical heights, {\cite[Chapter VIII]{Silverman}}]
For a coprime pair $A,B\in\Z[\sqrt2]$ representing $[A:B]$, twice its
logarithmic projective height is the sum of $\log\max(|A|,|B|)$ at the
two real embeddings. For a general integral pair, subtract the logarithm
of the absolute norm of the ideal $(A,B)$ from this sum. Equivalently,
for an algebraic number $\alpha$ of degree $d$ with primitive minimal
polynomial of positive leading coefficient $a$, one has
$\exp(dh(\alpha))=a\prod_{\alpha'}\max(1,|\alpha'|)$, with the
product over all conjugate roots. Both formulas use the absolute height,
normalized to be unchanged by extending the field of definition.

For a nontorsion
point $R$ on an elliptic curve over a number field and the absolute
logarithmic height of its abscissa, the canonical height satisfies
\[
 2\widehat h(R)=\lim_{v\to\infty}4^{-v}h(x([2^v]R)).
\]
It is unchanged by isomorphism of elliptic curves and translation by
torsion, is positive on nontorsion points, and
$\widehat h([n]R)=n^2\widehat h(R)$
\cite[Chapter VIII, Section~9]{Silverman}.
\end{quotedresult}
\begin{quotedresult}[Formal multiplication]
In the formal group of an
integral Weierstrass equation, the series for multiplication by $k$
has coefficients in the valuation ring and linear term $kZ$
\cite[Chapters IV and VII]{Silverman}.
\end{quotedresult}

\begin{lemma}\label{app:generator}
The torsion subgroup of $E_a(F)$ is $E_a[2]$, and $Q$ generates the
quotient by torsion.
\end{lemma}
\begin{proof}
Substitution gives $(2r)^2=(1+r)^3-a^2(1+r)$. The primes $17,23$
divide neither $2$ nor the norm $7$ of $a$, hence are good. For the
places with $(p,r\bmod p)=(17,6),(17,11),(23,5)$ the group orders
are respectively $20,16,24$. These counts follow from
\[
  1+\sum_{u=0}^{p-1}\sum_{v=0}^{p-1}
            {\bf1}_{\,v^2\equiv u^3-(3-r)^2u\ (p)}.
\]
The first two orders bound the prime-to-$17$ torsion by their gcd $4$,
and the third excludes $17$-torsion. The identity and the three points
with abscissas $0,\pm a$ realize order four. The nonzero ordinate of
$Q$ now shows it is nontorsion, and the quoted rank theorem applies
through the displayed isomorphism.

We give an elementary explicit height comparison for $E_a$. The ring
$\Z[r]$ is norm-Euclidean: rounding both rational coefficients in $F$
to nearest integers leaves $u+vr$ with $|u|,|v|\le1/2$ and
$|u^2-2v^2|\le1/2$. Consequently an abscissa can be written
$[A:B]$ with coprime integral coordinates. The duplication formula is
\[
 [A:B]\longmapsto[U:V],\qquad
 U=(A^2+a^2 B^2)^2,\qquad V=4AB(A^2-a^2 B^2).
\]
Its common ideal divisor divides $(r)^6(a)^4$. Away from $2a$, if
$U$ is nonunit then $A,B$ are units and $A^2=-a^2B^2$ in the residue
field, so $V$ is a unit. At $(a)$, if $a\mid A$, the element
$(A/a)^2+B^2$ is a unit since $-1$ is a nonsquare in $\mathbb F_7$.
Otherwise $U$ is a unit. At $(r)$ a common divisor requires both $A,B$
to be units. Put $A/(aB)=1+rc$ in the local ring. Then
$(1+rc)^2+1=2(1+rc+c^2)$. If $c$ is not a unit the parenthesis is
a unit. If $c=1+re$, expansion shows the parenthesis equals $r$ modulo
$r^2$. Thus the $r$-order of $U$ is at most six.

At either real embedding, putting $D=\max(|A|,|B|)$ gives
\[
 D^4\le U\le(1+a^2)^2D^4,
 \qquad |V|\le4 a^2D^4\le(1+a^2)^2D^4 .
\]
Here and below $a$ in an archimedean inequality denotes its value at
that embedding. The common ideal bound has norm
$2^6\cdot7^4=392^2$, and $N_{F/\Q}(1+a^2)=72$.
The projective height formula over a quadratic field therefore gives
\[
 4h(x)-\log392\le h(x([2]R))\le 4h(x)+\log72 .
\]
Iteration, division by $4^v$, and
$\sum_{i\ge1}4^{-i}=1/3$ give for nontorsion $R$
\begin{equation}\label{app:dupbound}
 h(x(R))-\tfrac13\log392
       \ \le\ 2\widehat h(R)\ \le\ h(x(R))+\tfrac13\log72 .
\end{equation}

Suppose $Q=[k]R+T$ with $|k|\ge2$ and torsion $T$.
Since $h(1+r)=\tfrac12\log(1+\sqrt2)$,
\[
  h(x(R))\le\tfrac13\log392+
        \tfrac14\bigl(\tfrac12\log(1+\sqrt2)+\tfrac13\log72\bigr);
  \qquad \exp(2h(x(R)))<137 .
\]
For a rational abscissa, its reduced numerator and denominator are
therefore at most $11$ in absolute value. For an irrational abscissa,
let $uX^2+bX+c$ be its primitive minimal polynomial, $u>0$.
Its Mahler measure $u\max(1,|x|)\max(1,|x^\sigma|)$ equals
$\exp(2h(x))$ by the projective height formula for a primitive
minimal polynomial. Thus $u,|c|<137$ and $|b|<274$ by the root and
coefficient identities. The discriminant equals $2s^2$ for a positive
integer $s$, since the root generates $\Q(\sqrt2)$ and the discriminant
is an integer (if $2(m/n)^2$ is integral in lowest terms, $n^2\mid2$).
We may enlarge the bounds to $u,|c|\le140$, $|b|\le280$, which give
$s\le280$ by $2s^2\le280^2+4\cdot140^2$.

Here is the finite enumeration in full. All coordinate pairs represent
reduced rational numbers $z_0+z_1r$ and the collection $S$ is a set.
The function \textnormal{sq} on a rational returns its nonnegative
square root if the numerator and denominator are integer squares, and
returns failure otherwise (negative arguments fail).
\begin{verbatim}
S = {(p/q,0) : -11 <= p <= 11, 1 <= q <= 11, gcd(p,q) = 1}
for u = 1,...,140:
  for b = -280,...,280:
    for s = 1,...,280:
      z = b*b - 2*s*s
      if 4*u divides z:
        c = z/(4*u)
        if abs(c) <= 140 and gcd(u,b,c) == 1:
          add both (-b/(2*u), s/(2*u)) and (-b/(2*u),-s/(2*u)) to S
for X in S:
  e+f*r = X*(X*X-(3-r)*(3-r))
  if f == 0: retain X if sq(e) or sq(e/2) succeeds
  else:
    g = sq(e*e-2*f*f)
    if g succeeds: retain X if sq((e-g)/2) or sq((e+g)/2) succeeds
\end{verbatim}
For the test, squaring $y_0+y_1r$ gives $e=y_0^2+2y_1^2$ and
$f=2y_0y_1$. For $f\ne0$, one has
$e^2-2f^2=(y_0^2-2y_1^2)^2$ and $y_0^2=(e\pm g)/2$; conversely a
successful nonzero $y_0$ gives $y_1=f/(2y_0)$. A zero $y_0$ cannot
arise from the test if $f\ne0$. For $f=0$ either $y_0$ or $y_1$ is
zero, as tested. The loops give $40{,}695$ candidates and the retained
set is
\[
 \{0,-a,a,1+r,23-17r,5/2-2r,2+4r\}.
\]
The last four are the abscissas of $Q,Q+(0,0),Q+(-a,0),Q+(a,0)$,
respectively, by the chord formula. Each has the canonical height
of $Q$, as does the negative point with that abscissa. None can give
$\widehat h(R)=\widehat h(Q)/k^2$ with $|k|\ge2$. This proves
primitivity in the rank-one free quotient.
\end{proof}

\begin{lemma}\label{app:index}
With $m=10{,}780$ and $P=[m]Q_0$, the group $[m]E(F)$ equals
$\Z P$ and $v_w(Z(P))>1$ at every place above $2,7,11$, normalized
by $v_w(p)=1$. For $N=[n]P$ in the construction one has $h(n)\le H_*+1$.
\end{lemma}
\begin{proof}
The first assertion follows from Lemma~\ref{app:generator} since $m$ is
even. We detail the local calculations on $E_a$. For
$X=x([2]Q)=57/8-(7/2)r$ one has $v_2(X)=-3$. The
curve equation gives $v_2(y([2]Q))=-9/2$, hence
$v_2(Z([2]Q))=3/2$. For the two odd primes, writing
$Z([k]Q)=z_0+z_1 r$ and $1/x([k]Q)=u_0+u_1 r$, the following are
computations with ordinary rational valuations on the two coefficients:
\[
\begin{array}{c|c|c|c|c}
p& k &(v_p(z_0),v_p(z_1))&(z_0/p,z_1/p)\bmod p
                         &(v_p(u_0),v_p(u_1))\\ \hline
7&28&(1,1)&(1,5)&(2,2)\\
11&10&(1,1)&(8,3)&(2,2)
\end{array}
\]
For reproducibility, binary double-and-add starts from the identity,
scans the binary digits of $k$ from left to right, doubling the
accumulator and then adding $Q$ for a digit 1.
For ordinary addition the slope is $(y_2-y_1)/(x_2-x_1)$, for
doubling $(3x_1^2-a^2)/(2y_1)$, and the output is
$(x_3,y_3)=(l^2-x_1-x_2,l(x_1-x_3)-y_1)$. Opposite points sum to
the identity. Pair multiplication and inversion use
\[
 (u,v)(u',v')=(uu'+2vv',uv'+vu'),\qquad
 (u,v)^{-1}=(u,-v)/(u^2-2v^2).
\]
Applying these instructions to $k=(11100)_2$ and $k=(1010)_2$ gives
the two rows. All the indicated local points reduce to the identity:
the abscissa has negative valuation because $1/x$ has positive
valuation. At either odd prime the parameter therefore has valuation
at least one. Its multiplication series under $[p]$ then has
valuation at least two. Multiplication by any further integer
preserves the indicated lower bounds, since the series has integral
coefficients and zero constant term. Now
$m=\operatorname{lcm}(2,7\cdot28,11\cdot10)$.
The parameter $Z$ is multiplied by $\lambda^{-1}$ under our isomorphism,
and $\lambda$ is a unit. This proves the claimed depth at every place.

For the height of the index, the primitive polynomial of $X=x([2]Q)$
above is $64X^2-912X+1681$ (with the letter $X$ now an indeterminate).
Both roots exceed one, so $h(x([2]Q))=\log41$. By
\eqref{app:dupbound},
$8\widehat h(Q)\ge\log41-\frac13\log392>1.$
Hence $2\widehat h(P)>m^2/4>1$. If $N\ne O$, write
$\rho(N)=r_1+r_2r$. Then $h(\rho(N))\le2H_*+\frac32\log2$ by
the height bounds for sums and products. On $E_a$ the abscissa of its
preimage under the isomorphism is $1/(\lambda^2\rho(N))$;
$2h(\lambda)=\log(3+2\sqrt2)$. The upper half of
\eqref{app:dupbound} consequently gives
\[
 n^2\le 2n^2\widehat h(P)
 \le 2H_*+\tfrac32\log2+\log(3+2\sqrt2)+\tfrac13\log72
 <2H_*+5.
\]
Thus $h(n)=\log|n|\le\frac12\log(2H_*+5)\le H_*+1$, using
$H_*\ge0$. At the identity $n=0$ and $h(n)=0$.
\end{proof}

\subsection{An absolute integer for the prime construction}
The letter $X$ below measures the size of a box. It plays no role in
the defining polynomial. Use Sun's $24$ pairwise independent primitive
integral homogeneous forms $l_i$, positive on a fixed closed box of area
$V>0$ excluding the origin, and $Q(X_1,X_2)=X_1^2+\alpha X_2^2$
with $\alpha$ a positive integer. The fixed modulus $m_0$ contains
$56$, every prime up to $1000$, $\alpha$, and all prime divisors of
all pairwise determinants. The prescribed class consists of units for
$Q,l_1,\ldots,l_{24}$ at $p\mid m_0$. On it each $l_i$ is $1\bmod8$,
$3\bmod7$, and differs from $-1\bmod p$ for $p\mid m_0$, $p>1000$.

\begin{quotedresult}[Prime asymptotic and sieve estimates,
 {\cite[Proposition 3.1 and Appendix A, (A.1)--(A.3)]{Sun}}]
Under the preceding hypotheses the count before the order exclusions is
$(1/2+o(1))B_X$, where
\[
 B_X=VSX^2/(\log X)^{25},\qquad
 S=\prod_p\sigma_p/(1-1/p)^{25}>0.
\]
Here $\sigma_p$ is the Haar probability of the prescribed congruences
and unit tests on the original pair. For a chosen pair of distinct
forms, the lifting to two sums of two squares has real volume
$\pi^2 b_0 V X^2$ and local survival densities
\[
 \mu_p=|b_0|_p\kappa_p^2\sigma_p,\qquad
 \kappa_2=2,\quad \kappa_p=1-\chi_{-4}(p)/p\quad(p>2),
\]
where $b_0$ is their absolute determinant. Conditional on the two
unit norm values, the two representations are uniform and independent,
also at primes dividing $b_0$. For a single local order event of
conditional probability $\theta$, Sun's Selberg bound uses the preceding
volume times $\theta\prod_{p\in I}\mu_p/G$, with boundary error
$O_{\rm data}(X^{1.6})$. Here $I$ consists of the prime divisors of
$m_0$ and the event prime, $R=X^{1/100}$,
$z=R^{1/L_0}$, and
\[
 G=\sum_{d\le R}\prod_{p\mid d}\frac{g(p)}{1-g(p)},
 \qquad g(p)=1-\mu_p\le 32/p \quad\text{for }p\notin I.
\]
The sum runs over squarefree products of primes $p\le z$ outside $I$.
The error bound holds uniformly for a moving event prime up to
$X^{1/100}$ in the same-index and cross-index events, and for each
fixed prime power in the high-power event. For larger moving primes
Sun's direct counts in Appendix A give a total $o(B_X)$ for fixed data.
\end{quotedresult}

\begin{quotedresult}[Classical prime products, {\cite{Davenport}; \cite[Appendix A]{Sun}}]
With $p$ running over rational primes, $\gamma$ Euler's constant, and
$\chi_{-4}$ the nonprincipal character of conductor four,
\[
  \sum_{p\le z}\frac{\log p}{p}\sim\log z,\qquad
  \prod_{p\le z}(1-1/p)\sim\frac{e^{-\gamma}}{\log z},
  \qquad \prod_p(1-\chi_{-4}(p)/p)=L(1,\chi_{-4})^{-1}.
\]
The last product is taken in increasing prime order. The value
$L(1,\chi_{-4})=1-1/3+1/5-\cdots=\pi/4$ is the alternating
series for $\arctan(1)$.
\end{quotedresult}

\begin{lemma}\label{app:sieve}
In Sun's order-divisibility condition one may take
\[
  Y_0=2^{450},\qquad j_0=2000,\qquad
  C_0=\prod_{\substack{p\le Y_0\\p\ {\rm prime}}}p^{j_0},
  \qquad C=154C_0.
\]
\end{lemma}
\begin{proof}
Take $L_0=128$ and fix an event at the prime $\ell$. Write
$I=\{p:p\mid m_0\}\cup\{\ell\}$. Give each squarefree product $d$ of
primes $p\le z$ outside $I$ weight $\prod_{p\mid d}g(p)/(1-g(p))$,
initially allowing all such products regardless of size. After normalization,
each eligible prime $p$ occurs with probability $g(p)$. Thus
\[
 \mathbb E[\log d]
 =\sum_{\substack{p\le z\\p\notin I}}g(p)\log p
 \le 32\sum_{\substack{p\le z\\p\notin I}}\frac{\log p}{p}
 \le 32\sum_{p\le z}\frac{\log p}{p}
 =\bigl(\tfrac14+o(1)\bigr)\log R .
\]
The first inequality uses Result~A.6 only on the indicated primes.
The second adds nonnegative terms. The final estimate follows from
Result~A.7 and $\log z=(\log R)/128$, uniformly in $\ell$.
For sufficiently large $X$, Markov's inequality places at least half the
mass on $d\le R$. The total weight is
$\prod_{p\le z,\,p\notin I}(1-g(p))^{-1}$, so
$1/G\le 2\prod_{p\le z,\,p\notin I}\mu_p$.

Multiplying by the local factors from Result~A.6 gives the identity
\[
 \left(\prod_{p\in I}\mu_p\right)
 \left(\prod_{\substack{p\le z\\p\notin I}}\mu_p\right)
 =
 \left(\prod_{p\le z}\mu_p\right)
 \left(\prod_{\substack{p\in I\\p>z}}\mu_p\right).
\]
Since $m_0$ is fixed, all its prime divisors are at most $z$ for
sufficiently large $X$. The last product is then $1$ if $\ell\le z$
and $\mu_\ell$ if $\ell>z$. In the latter case $\mu_\ell\le1$ because
it is the probability of satisfying the local conditions under normalized
Haar measure. The conditional probability $\theta$ of the order event
remains a separate factor in both cases. Therefore the main term is bounded by
\[
                  2\pi^2 b_0 V X^2\theta\prod_{p\le z}\mu_p .
\]
All primes dividing $b_0$ occur below $z$ eventually because they divide
$m_0$. Their absolute values in the product cancel $b_0$. The ordinary
Euler product in prime order at one for the character modulo four and
$L(1,\chi_{-4})=\pi/4$ give
$\prod_p\kappa_p^2=4/L(1,\chi_{-4})^2=64/\pi^2$.
Mertens' product theorem gives
$\prod_{p\le z}\sigma_p\sim S(e^{-\gamma}/\log z)^{25}$.
Consequently the main term is eventually at most
$256(12800)^{25}\theta B_X<2^{400}\theta B_X$. All asymptotics here
involve the fixed data; the displayed inequality is uniform in the
moving event prime because that prime was absorbed before passage to
the fixed product. The boundary estimate is unchanged for the chosen
$L_0$: in Sun's (A.3) argument it is
$O_{\rm data}(X^{1.51}R^6)=O_{\rm data}(X^{1.6})$.

For a prime value $p_i=A_i^2+B_i^2$, with $A_i$ odd, the two reduction
orders are $p_i+1\pm2A_i$. For a fixed unit norm at an odd event prime
$\ell>1000$, the norm fiber has at least $\ell-1$ elements. Each order
divisible by $\ell$ fixes $A_i$ modulo $\ell$ and then gives at most
two choices for $B_i$. The conditional probability that either order
is divisible by $\ell$ is at most $4/(\ell-1)$. At two distinct
indices, independence given the norms bounds the joint probability by
$16/(\ell-1)^2\le32/\ell^2$. At one index divisibility of both orders
forces the norm to be $-1$ and $A_i=0$. This is excluded if
$\ell\mid m_0$. Otherwise the first condition costs at most
$1/(\ell\sigma_\ell)$ since the primitive form defines a nonzero
linear map modulo $\ell$. Here $\sigma_\ell\ge1-26/\ell$ by the union
bound for at most 26 excluded lines. Given the norm, the second condition
costs at most $2/(\ell-1)$. Their product is also at most $32/\ell^2$.

For a fixed power $\ell^{j_0}$, fixing the norm and a sign leaves at most
two possible classes for $A_i$, since solving $2A_i$ equal to a specified
residue has at most two solutions. At a fixed such value the square
congruence for $B_i$ has at most $4\ell^{\lfloor j_0/2\rfloor}$
solutions. Indeed if its right side is zero the bound follows from
$\ell^{\lceil j_0/2\rceil}\mid B_i$; otherwise its valuation must
be $2v<j_0$, and division by $\ell^{2v}$ gives at most four roots
for a unit square, each with $\ell^v$ lifts. Sun's norm-fiber counts
give at least $\ell^{j_0}/2$ elements for odd $\ell$ and at least
$2^{j_0}$ for the allowed unit norms at 2. Summing over signs yields
the bound $32\ell^{-j_0/2}$.

There are at most $24^2$ one-index or two-index events for a moving
prime. Above $Y_0$ and up to $X^{1/100}$ their combined main-term
cost relative to $B_X$ is at most
$2^{400}24^2\cdot32/Y_0<1/10$ by comparison with
$\sum_{n>Y_0}n^{-2}$. For $\ell\le Y_0$, remove the event
$\ell^{j_0}$ dividing either order at any of the $24$ indices. Its
total relative main-term cost is at most
$2^{400}24\cdot32Y_0\,2^{-j_0/2}<1/10$. The moving-prime errors sum
to $O_{\rm data}(X^{1.61})=o(B_X)$ and the fixed-power errors form
a fixed finite sum of $o(B_X)$ terms. Together with the quoted estimate
above $X^{1/100}$, these leave a positive fraction of the
$(1/2+o(1))B_X$ tuples. At a surviving tuple every prime common to
two orders at different indices, or to opposite orders at one index,
is at most $Y_0$. At such primes each order has valuation less than
$j_0$. Thus the gcd of the least common multiples of the plus and
minus orders divides $C_0$, for every orientation. It follows as
well that the gcd of the two least common multiples at different
indices divides $C_0$, by giving a maximal valuation at each of those
indices opposite orientations. The integer $C_0$ is a multiple of
$14$. This verifies the order hypotheses used in Sun's slope and
point realization.
\end{proof}

In the application the hypotheses on the forms, box and congruence
class are those supplied by the proof of \cite[Lemma~3.3]{Sun}.
Section~\ref{sec:completeness} checks the conditions on $U_0,V'_0,e,d$
that allow Sun's construction to be applied at every nonnegative input.
In particular its choice $i=0$ is compatible with this single value of $C$.

\end{document}